\documentclass[a4paper,10pt]{amsart}
\usepackage{amsthm,amsmath,amssymb,amsfonts}
\usepackage[T1]{fontenc}
\usepackage[utf8]{inputenc}
\usepackage{verbatim}
\usepackage{marvosym}
\usepackage{stackrel}
\usepackage{graphicx}
\usepackage{eucal}
\usepackage{bbold}
\usepackage[svgnames]{xcolor}
\definecolor{blue(munsell)}{rgb}{0.0, 0.5, 0.69}
\usepackage{lipsum}
\usepackage{svg}
\usepackage{bbm}
\usepackage{caption}
\usepackage{enumitem}
\usepackage{mathtools}
\usepackage{epigraph}
\usepackage{color}
\usepackage{microtype}
\usepackage{relsize}
\usepackage{amsfonts}
\usepackage{adjustbox}
\usepackage{subfig}
\usepackage{framed}
\usepackage{hyperref}
\hypersetup{
    colorlinks = true,
    linkbordercolor = {red},
   	linkcolor ={blue},
	anchorcolor = {pink},
	citecolor =  {red},
	filecolor = {blue},
	menucolor = {blue},
	runcolor =  {blue},
	urlcolor = {blue},
}
\usepackage{cleveref}
\usepackage{trimclip}

\DeclareFontFamily{U}{min}{}
\DeclareFontShape{U}{min}{m}{n}{<-> udmj30}{}

\usepackage{stmaryrd}
\usepackage{tikz}
\usepackage{tikz-cd}
\usepackage{quiver}

\theoremstyle{definition}

\newtheorem*{thm*}{Theorem}

\newtheorem*{prop*}{Proposition}

\newtheorem*{war*}{Warning}

\title{Mathematics in the age of artificial arvicolae}

\author{Ivan Di Liberti}

\address{
Ivan \textsc{Di Liberti} \newline
Department of Philosophy, Linguistics and Theory of Science\newline
University of Gothenburg\newline
Gothenburg, Sweden\newline
\href{mailto:diliberti.math@gmail.com}{\sf diliberti.math@gmail.com}
}

\begin{document}

\maketitle

\begin{abstract}
    We peek at the current interactions between mathematics and LLMs. After framing the current state of affairs we comment on their relevance and impact on the subject and its underlying community. \noindent\textbf{MSC2020.}   00A30, 00A35, 01A67, 01A80.
\end{abstract}

\section{Introduction}
The general motivation for this article is to offer a better framework for understanding the value and the impact of artificial intelligence in the landscape of mathematics.

There has been an enormous amount of anxiety in and around the mathematical community, \textit{prompted} by recent advances in artificial intelligence~\cite[\S3]{BrandenbergerMularczykWoodruff2026}, \cite{Tillmann2026}. This has led people to some strange conclusions, often to the effect that mathematicians should no longer exist, that they are no longer relevant, or that mathematics is a solved field or, as they (seem to enjoy) say(ing), \textit{cooked}. In this brief article, I would like to explore the meaning of this statement and possibly better understand it.

Ultimately, if the reader agrees that mathematics is culture, that culture controls our understanding of reality, and that it is extremely important for humans to participate in the production of culture, then there is no reason to proceed with the rest of the paper (see also \cite{Avigad2026,Wilder1981}, \cite[\S\S2--3]{EtingofGerovitch2026}). 

This document is a \textit{reaction}, which means that it has an ideal interlocutor, with a collection of opinions that I am engaging with. While often the interlocutor is external to the mathematical community, the intensity of the dismay and resentment that we see the mathematical community emanating shows that some mathematicians share deeply the same opinions of those that are strangers to the subject. 

In a \textit{fair} simplification, the word of \textit{the twitter} is that since the job of mathematicians was to provide solutions for (mathematical) problems, and since these problems now easily find solutions in a quite small number of prompts, there is no reason anymore to make a big fuss of mathematics as a human endeavour \cite{Mostaque2026,WissnerGross2026}. The last part of the statement has the expected incarnations: mathematicians should not be hired, mathematical education should be disincentivised, mathematical research should be entirely automatised \cite[discussion on p.~1]{KoberdaKontorovich2026}. 

A certain portion of the mathematical community is trying to respond to those harsh statements by explaining that many of the big conjectures that we were working on were just \textit{benchmarks}~\cite{AvilaEtAl2026}, \cite[\S\S5--6]{Tao2026} and that a solution that nobody understands cannot be regarded as such fully \cite{Cohn2026,Thurston1994}. We have seen several important voices in the mathematical community failing to communicate this crucial point effectively. 

I completely agree with these voices, and will try to contribute to this intellectual debate in this paper. My opinion is that in order to fully explain this point to those that do not speak mathematics on a daily basis (and even to those that do), one has to clarify the sense in which

\begin{center}
    Mathematics is a science, with a precise subject matter.
\end{center}

I will articulate this statement in order to explain practically the job of a mathematician, which -- since a mathematician is just a scientist -- consists of
\begin{enumerate}
    \item formulating hypotheses about their subject of study,
    \item  testing those hypotheses against experiments, collecting empirical data,
    \item interpreting the final output of such experiments in a paper.
\end{enumerate}

 This is to finally come to the conclusion that \textit{at the moment} AI has largely impacted only (2), thus dismissing any claim that the job of a mathematician has entirely been obliterated. 
 
 Some people will think that in making this statement I am simply not aware of the capacities of the most recent models. I encourage these people to hold their breath, and listen to my argument for at least two reasons: the first one is that hopefully they will learn something about what the cultural value of mathematical progress is, and the second one is that I will discuss a future in which (1), (2) and (3) have indeed been achieved anyway by AI at the end of the document for the sake of speculation.
 
\looseness=-1  Hopefully, this \textit{rising sea} will convince people that this (and indeed any) science should remain a human activity, as it is the interface with the world that surrounds us.

\section{Mathematics as science}

It is well known that some people claim mathematics is a science, while others claim it isn't. Let's start with what people generally say about mathematics \textit{not} being a science.

A science is often described as the meticulous study of a phenomenon or of reality, using some kind of rigorous methodology. Now, it is not my intention here to open a discussion on the philosophy of science, so we will take this, simple as it is, as our working definition, and everyone can fill in the additional details if they like.

Clearly, nobody would dispute that mathematics is a meticulous study, yet we understand the sense in which mathematics \textit{lacks} an evident \textit{phenomenon} for its scientists to stare at all day. There is no fire, no bacteria, no wind, not even an atom, no complex social behavior, not even an evident \textit{force} that could qualify as an object of investigation. \textit{So how can mathematicians even dare to claim that their practice is a science?}

Relatedly, many observe that the \textit{stuff} mathematicians often talk about only exists in our mind, and thus lacks the empirical grounding that we ask both natural and social sciences to have.

These come across as natural questions, and are substantiated by very intense debates. The former comes from a particularly positivist tradition, and the latter percolates through the philosophy of mathematics, often going under the name of platonism vs anti-realism.

The general consensus on the topic, or at least something on which everyone seems to agree, is that \textit{fire} is a phenomenon that pertains to the science of physics for which we have mathematical modeling, and in this sense every piece of mathematics has some subject of study motivated by some observable scientific phenomenon. This is the typical point of view of those who see mathematics as an auxiliary discipline, sitting alongside the other sciences.

While there is evident truth to this general consensus, I think it is useful, especially to understand mathematics as a social phenomenon, to reframe mathematics as the \textit{science of deduction}~\cite[cf.~\S1]{Peirce1881}. 

So, I claim that there is a clear phenomenon that we mathematicians look at, indeed stare at, continuously when we do mathematics---a beast about which we take notes on a piece of paper or a whiteboard and whose routine and behavior we try to capture in our papers. That creature is the burning fire of our internal and inherent deductive system at work, the phenomenology of inference. 

 It is so hard to acknowledge the existence of this creature because it is the very pair of eyes through which we filter reality. Think of all the \textit{ifs} and \textit{thens} that populate our minds when we go through our to-do list first thing in the morning. Think of the very fact that, when we count the objects in a room, we all see the same \textit{number}, and that we cannot disagree that an apple \textit{is} an apple. Think of the way our minds draw conclusions from hypotheses. And of the fact that these conclusions seem completely evident to us. In the same way, it seems evident to us that a plant is green when we look at it. Mathematicians are fascinated by (logical) \textit{evidence} in a way that makes them, if you will, unwitting neuroscientists.

At this point a coming out is due to the reader. The author of this document self-identifies as a mathematical logician, and one should face the natural criticism that the description I am offering of mathematics as \textit{the science of deduction} seems to fit logic better than it does mathematics. This natural criticism gives me the opportunity to clarify that sometimes neat distinctions are not helpful to anyone's understanding. Clearly, some people may be fascinated by deduction and analyse it via its very phenomenology, i.e. by taking meticulous notes about its behavior when confronted with the challenges of everyday life (geometry, algebra, probability), while others may decide to take a more existential approach to it, questioning its very nature and trying to describe \textit{its soul}. Some of them will think that a full understanding of deduction needs a \textit{synthesis} of the two.

Clearly, I acknowledge that there is some imprecision in the description I am presenting. When we think, for instance, of the role of mathematics in the formalization of physics, we do understand that the physical evidence on which we base our hypotheses and which sets our deductive system in motion is itself very much part of the science we are developing. There is also an engineering nature to mathematics, in that we set out to design a tool that we will then use in order to interact with reality. In this sense, mathematicians are always developing a \textit{technology}.

This being said, while I myself would be quite reluctant to reduce mathematics to staring at our deductive system, and while I do acknowledge the importance of the \textit{oomph} coming from reality, I do think that this point of view captures an extremely important aspect of mathematical practice. Visualize the almost absurd care with which mathematicians put together a definition, and of the amount of time we are willing to spend trying to understand what we would still be able to deduce if we removed \textit{one word} from it~\cite{Lak76}.

Again, the whole field of logic bears witness to this fascination, as do the crisis in the foundations of mathematics and the interest that mathematicians have taken (and still take) in those foundations. The individual geometer, the individual algebraist, may or may not be entirely aware of what I am describing. Yet, in the very process of trying to solve a concrete problem, they too are staring at the brutal evidence of basic algebra and taking notes on its phenomenology. We encourage the reader to have a look at Rotman's work~\cite{Rot03,Rot88}, which is so closely related to our point of view that one could claim that this section is a political rebranding of his original ideas.

\section{The age of artificial arvicolae}

Now that we have discussed the sense in which mathematics (a) is a science, (b) has a precise subject matter, and (c) has the job of formulating epistemologies of reality to accommodate the evidence of its subject matter, let me discuss the sense in which it is a \textit{special} science.

A typical feature of---say---biology is the possibility of torturing mice in order to extract information about life. This feature is shared by particle physics, where one can shoot electrons in a collider to see what happens. So, the subject matter of many sciences is (accessibly) \textit{abundant} in a statistically relevant way, besides being more evident to many\footnote{I am aware that this description does not entirely apply to macroeconomics, which I would stilly classify as a science (at least in its intention). This article must simplify on several occasions in order to distill a point, and the reader will have to be forgiving on many occasions.}.

It goes without saying that mathematics has an animal to torture in order to study our deductive system. The arvicola of mathematics is\footnote{One really should say \textit{sits in the skull of...}} its own researcher: \textit{the mathematician}.

What has been historically unique to mathematics, though, is that each one of its scientists has direct access to only \textit{one} mouse. This is a special sense in which we truly see how easy it is to draw a parallel with art and to associate mathematical activity with a \textit{humanist} subject. It also explains many of the strange, seemingly unique behaviors of mathematicians inside the scientific community. The scarcity and the individuality of its mice have created a certain mythology of arvicolae. The very special one that has provided the deductions for a certain result \textit{certainly} deserves a section in a history book. Hiring should be based on special types of beauty contests, often highlighting the muscular capabilities of one specific subject, and so on and so forth. So many of the quirks of the community suddenly \textit{make sense} from this perspective. Even the historical tension between \textit{theory builders} and \textit{problem solvers}~\cite{Gowers2000} can be resolved in the tension between \textit{the scientist} and \textit{the mouse}.

The revolution we are witnessing is the age of \textit{artificial arvicolae}. Artificial intelligence has provided access to a \textit{synthetic} model of our deductive system, which, on a very muscular level, has proven to be stronger than the existing mice. The \textit{Ratigan} of them all.

This is an earthquake for the field, and an absolute revolution in our understanding of what it means to do mathematics. It is also the reason why this essay needed so many words to get to this point, as we now \textit{hopefully} have enough epistemological framing to understand its repercussions.

\begin{enumerate}
    \item We clearly understand why some people think that \textit{mathematics is cooked}.
Several communities that exist in the proximity of mathematics, like computer science or economics, have trouble understanding the \textit{epistemological} achievements of mathematics and tend to identify the job of a mathematician with the job of their deductive mouse. This is not to say that that part of the job was not a major one until yesterday, but it is certainly to say that nobody would tell biologists that their research is carried out by the mouse.
\item We also understand the \textit{panic} that is spreading inside the mathematical community. It is indeed true that the identification between the scientist and their object of study was so deep and profound, even for practitioners of mathematics, that a number of individuals experience the AI revolution as a combination of the following: an existential threat, a genetic abomination, and ultimately something \textit{unfair} and \textit{gross}.
\item There is still a lot of mathematics to do and, most importantly, \textit{to understand}. We are seeing a big flourishing of communities and repositories~\cite{OpenAI2026,Hexagon2026,Bloom2026} sharing raw and impenetrable proofs provided by LLMs that no mathematician currently understands. Personally I see this as if biologists were sharing their datasets without accompanying them with a paper that puts together their understanding of and reflections on those collected data. Now that we finally have mice to test, and we can collect a lot of raw material, and, maybe even most importantly, we are finally strangers to those empirical data, we should put time into reflecting on them, offering our interpretation of their meaning, ultimately \textit{deciding} their meaning.

\item We still need papers. Next to the communities and repositories we have discussed, we are seeing an increasing hunger for encyclopedic works that absorb the whole corpus of mathematics \cite{TauCeti2026,FormalPapers2026}. This is clearly nothing new. Wikipedia, the nLab, and the Stacks Project had similar ambitions. Yet, with the advent of AI and the participation of strongly GitHub-minded people in the production of mathematics, some have convinced themselves that the future of research will look very much like the recent past of coding. A vast community contributing little lemmas to enormous projects \cite{Kontorovich2026}. I have nothing against this scheme, but I am reluctant to think that this methodology \textit{should} replace old-fashioned papers. Papers offer the opportunity to sidestep an existing epistemology and propose a truly new account which is not inherently incremental. They are thus the main way to genuinely \textit{innovate}. This point will hopefully become more evident in the final section of the paper.

\item It is still on us to decide what to make of this meaning, and what the next direction to take with our intellectual curiosity is.
\item We should still train researchers to be arvicolae (even if partially) because this is the only way they can be sharp enough to interpret the data produced by the artificial one. 
\end{enumerate}

The mathematical community has to find new meaning in new practices, has to find new benchmarks and possibly new research directions. This will take time. I hope that this piece will help everyone understand where I believe the value of the mathematical endeavor truly lies and, more precisely, what contributions mathematicians bring to the table. I also hope that this document will bring a little serenity to my colleagues and will help mitigate the frankly strange hunger that I see around me for the death of mathematics as a subject.

\textit{We are not done yet, though.}

\section{The age of artificial researchers}

The reader might have come to conjecture that the story I'm telling is a story where mathematicians have emancipated themselves from being their own slaves, and now they finally join the true scientific community where we can enslave another creature and use that as a place to do experiments and learn from nature. Here again, nature is the inherent evidence of our deductive system that we find, and we cannot escape from finding, absolutely true and self-evident. Now, this is not exactly the story that I am pushing here, and that's not the story that I \textit{care} to push.

Even worse, the \textit{true} scientist may think that what I have put together is some kind of articulated philosophical gymnastics to recontextualise my relevance and save -- ultimately -- my job, so that we, almost erased mathematicians, could join the lifeboat abandoning the sailing ship. To \textit{Rose}, I say:

\begin{center}
    \textit{Rex sedet in vertice, caveat ruinam}.
\end{center} 

At the moment, it seems quite evident to me that the critical abilities required to direct the scientific endeavor are very poorly displayed by machines, even the best ones. One still has to tell them, with a certain precision, what one wants them to do, and their conjectures are often lame and cheap. So, while our arvicolae (whether natural or artificial) busy themselves with the deductions, the \textit{real job} of a scientist, that of formulating conjectures, asking questions and deciding which of these questions it is worth spending the next twenty years of one's life trying to answer, seems to be quite safe.

Yet, when I think about the cognitive advantages that I have over, say, \textit{a rock}, I am under the impression that the distance between the two of us is considerably greater in terms of sheer deductive muscle than it is in terms of critical thinking.

I find it perfectly conceivable that, at some point, artificial intelligence will start displaying these abilities too, and that our artificial arvicolae will end up being \textit{muscularly} better than we are at deciding what is worth thinking about\footnote{In the process of writing this paper the first attempts to this new shift are starting to surface, see~\cite{AnthropicConjectures2026}.}.

In such a scenario, I do find it extremely dangerous that humans might progressively lose all agency in the production of scientific knowledge and, ultimately, all understanding of what is being produced at the very frontier of what we would keep referring to, for some rather mysterious reason, as \textit{our} knowledge. 


This is precisely where I see the danger of having large language models do research with us, and even more so of having them do research on our behalf. Indeed, there is no way for us to truly participate in the discoveries that these machines might make if we do not participate in the elaboration of, or at the very least learn, the language that they put together in order to make sense of their discoveries~\cite{Gigli2026}.

Like we did before for mathematics when we placed it in the realm of science, I would like to take a step back on our framing of science to better place it in the realm of culture. I devote the next subsection to this reframing, so that the final lines of this note will become more powerful and meaningful.

\subsection{Science as an epistemological quest, seu discoveries as inventions}

In a first approximation we like to think of science as the most objective activity that humans perform, as our job is to describe things as they are. Despite having been challenged many times through history, this perspective on science reigns among scientists themselves.

Going back to mathematicians, for example, we see that the activity of providing new definitions and
developing the theory they entail, together with the freedom that practitioners enjoy in giving such definitions, leads
several mathematicians to reject the descriptive lab coat that the role of a scientist
would require them to wear, considering their job much more creative than positive.

I think that what those mathematicians fail to
acknowledge is the clearly epistemological contribution of -- say -- Darwin to the formulation of a theory of evolution, and they do not understand that the natural sciences go far beyond a complete enumeration of the mating types of a given species of fungus
and include questions such as \textit{What counts as life? In what sense can we talk about
genders among animals?} and \textit{What makes an animal an animal in the first place?}

Now, how much do we have to \textit{invent} in order to be able to describe things as they \textit{are}? It is clear that human knowledge comes from the observation of the reality into which we are thrown, and in that sense, everything we learn is a \textit{discovery} made during our tour through the landscape of the world. That being said, humans \textit{wrap} language around their discoveries, and that shapes the way we understand them.

Let me very briefly examine three examples of this paradigm, namely Darwin's theory of evolution, the Copernican revolution, and the Kantian revolution that brought about the transition from naturalism to psychologism in philosophy\footnote{I apologize for the incredibly broad strokes with which I will portray these extremely important achievements of humanity. This section is much longer than I would have liked and should only serve as a foundation.}. In all three cases, the objective \textit{trauma} of human exploration of reality tells us

\begin{itemize}
    \item that there is great diversity among animals and that such diversity seems to respond to the environment in which they live,
    \item that there are other celestial bodies besides the one we sit on, and
    \item that we perceive some existing reality.
\end{itemize}

 Darwin's formulation of the theory of evolution marks a profound paradigm shift with respect to the Lamarckian approach. Copernicus's model of the solar system completely shifts the focus with respect to the theory of epicycles, and finally, Kant's notion of the phenomenon opens the doors of the inner self to the Humean theory of belief\footnote{The precise history and attribution of these discoveries are irrelevant to the point we are trying to convey. Even the correctness of their underlying theories is irrelevant to our point.}. In all these cases, the researcher has offered a new \textit{epistemology} through which to interact with reality, so that, in a sense, a \textit{fact} is ultimately an \textit{artifact}.

I will not embark on a debate about correctness because such a debate has no bearing on the point we are trying to make. For as long as a specific narrative is firmly established, humans fall under the \textit{spell} of the idea that such an epistemology \textit{is real}, and that shapes the way they understand their reality. This is especially evident in the tragic examples of witch hunts and religious wars.

Humans medicate the bruises of reality with the \textit{pharmakon} of language. They build totems, sing songs, tell stories, gather around the fire. They have rituals and customs. They carve wood, they decorate, they draw representations, they \textit{tool} objects. Ultimately, they cast meaning over what they experience. This is \textit{the} point of continuity between science, religion and mythos. 

This general intuition is not original and has been much better articulated and explored at the intersection of cultural anthropology and semiotics. See, for example, the work of \cite{Geertz1973,LeviStrauss1962,Cassirer1944}.

\subsubsection{Mathematical epistemologies}
Since the main topic of this essay is still to understand the role of mathematics in this specific moment of history, I will now proceed to explore some contributions of mathematics to our epistemology of reality, as a specific example to better explore the phenomenon I am describing. The discussion will also help us later on to discuss the role and work of a mathematician beyond the established task of solving very hard puzzles and \textit{sudokus}.

If we look at the history of geometry from ancient Egypt to modern times, we see how the notion of \textit{area} emerged, possibly as it was incredibly useful in discussing fields and crop production. Together with other simple elements of geometry, this notion helps us navigate the physical space we live in.

The development of physics required more and more complex geometric objects, from the Cartesian plane to those needed to accommodate Lagrangian mechanics, which required a much more subtle analysis of quantities than \textit{base times height} could offer. These pieces of mathematical language offer a framework in which precise questions can be posed and answered in ways that probably feel almost necessary to us, so that it is easier to identify these notions as discoveries than as inventions. This is particularly true of the notion of \textit{area}.

Yet, when we consider the much more recent mathematics of the twentieth century, it is evident that the border between invention and discovery becomes very blurred. Topological spaces emerged at a historical moment when approaches to the very notion of a \textit{geometric object} were blossoming everywhere---Fréchet's \(L\)-spaces, metric spaces, Riesz's spaces defined in terms of accumulation points and Hausdorff's neighborhood spaces, to mention just a few~\cite[p.~221]{Moore2008}.

Ultimately, the notion of a topological space took center stage in geometry for some years, but the scientific debate surrounding the notion of a geometric object has never stopped, and it is clear to everyone who has thought about this long enough that there is something contingent about the historical development of the subject.

One can understand Steenrod's paper \textit{A convenient category of topological spaces} \cite{Steenrod1967} as a call to action to identify better or tamer notions of a topological space. More radically, recent developments in the theory of anima and infinity groupoids, or homotopy types~\cite[Lecture~II, p.~15]{Scholze2023}, prove that the notion of a topological space is anything but final. In this intellectual discussion, one must also mention the theory of locales~\cite{Johnstone1983} and that of Grothendieck topoi~\cite[Promenade, \S\S13--14]{Grothendieck2022} as more foundationally oriented challenges to the notion of space.

None of this is to deny that this particular choice, whether a matter of chance or opportunity, has given us so many results and such a deep understanding of geometry.

Another great example of a similar phenomenon is given in a very recent paper by Hamkins \cite[\S9]{Hamkins2024}, in which the author explores how the continuum hypothesis could have become a standard axiom of ZFC had the field developed differently.

One last example of this phenomenon is Gauss's \textit{invention} of the notion of curvature. This notion enriches the landscape of human culture and is a perfect \textit{quantitative narrative} for making sense of the fact that it is very hard (impossible) to reproduce distances faithfully on a plane. Now, did Gauss \textit{invent} or \textit{discover} curvature? In the abstract of his \textit{Disquisitiones generales circa superficies curvas}~\cite[p.~45]{Gauss1902}, Gauss himself describes the purpose of his investigation as being ``to open up other new points of view and to develop some of the new truths which thus become accessible.''

I have just spent several pages trying to explain what I understand by the word \textit{thus} in this sentence. It is in this \textit{thus} that the polarity between discovery and invention \textit{evaporates}.

\subsection{Humans in the creation of epistemological artifacts}

Assume that, a couple of hundred years ago, in the process of putting together a geographical map, we had asked an artificial researcher whether it was possible to reproduce faithfully on a piece of paper the distances between the points of a small portion of a sphere. And assume also that, in the very few seconds that it took it to inform us that unfortunately this was impossible, it had gone through the trouble of inventing the notion of curvature and developing a considerable portion of differential geometry.

In such a scenario, I would be quite happy to have the LLM provide us with a very elegant elementary proof of this fact, which makes no use whatsoever of the notion of curvature. \textit{Eppur è curvo}.

Among the many things that we would have missed about curvature is the very fact that the question we had asked could be a question about curvature (see also \cite{Rav99}). Personally, I find it considerably more interesting to learn that, in a very precise sense, the piece of paper on which I was unsuccessfully trying to draw my geographical map is still perfectly flat when I roll it up and put it away. In this sense, Gauss has been a little too modest in describing the achievements of his investigation. Besides the new truths, there are an enormous number of very interesting questions which thus become accessible to us.

I hope that by now the reader understands the rather generous sense in which I have been using the expression participating in the production of culture. My personal contribution to the invention of the notion of curvature has been, all in all, quite modest. Yet, I do not have the impression that I have missed curvature. Personally, I would be happy to learn some differential geometry from an artificial arvicola. I would find it considerably more disturbing if the only creature capable of learning differential geometry from an artificial arvicola were another artificial arvicola.

We cannot afford to miss the next curvature, or the next recontextualization of evolution. The day we abdicate our role in the production of human culture and leave it entirely to machines is \textit{precisely} the day we sign up for \textit{The Matrix}. 

\section*{Acknowledgements}

These have been very hard months. I am grateful to all the friends, colleagues, and students who have listened to me while I was developing these thoughts, and to those who have contributed to their development with questions, challenges and provocations. I am thankful to Alexander Almér, Nathanael Arkor, Elia Bruè, James De Santis, Lukas Fix, Stefano Gioffrè, Eleni Gregoromichelaki, Ryuya Hora, Nikolai Ilinykh, Andrea Papini, Maurizio Ragusa, Umberto Tarantino, Lingyuan Ye, and the whole Logic Group at the University of Gothenburg, with whom I have had the most animated conversations on the subject. I am sorry to Graham Leigh for having discussed this subject so often during our climbing sessions.

 \bibliography{thebib}
 \bibliographystyle{alpha}
\end{document}